\documentclass[11pt]{amsart}
\usepackage[T1]{fontenc}
\usepackage{lmodern}
\usepackage{amssymb,amsmath,amsfonts,amsthm}
\usepackage[letterpaper,textwidth=6.23in,textheight=8.9in,centering]{geometry}
\usepackage{microtype}
\usepackage{xcolor}
\definecolor{linkblue}{RGB}{25,66,116}
\usepackage[colorlinks=true,allcolors=linkblue,hypertexnames=false]{hyperref}
\hypersetup{pdftitle={Aperiodic Classes, Newhouse Phenomenon and the Strong Palis Conjecture},
  pdfauthor={Fan Yang and Jiagang Yang},
  pdfsubject={Research announcement. Proposed proofs awaiting verification.}}
\newtheorem{main}{Theorem}

\DeclareMathOperator{\Diff}{Diff}
\DeclareMathOperator{\HT}{HT}
\DeclareMathOperator{\Cyc}{Cyc}
\newcommand{\cD}{\mathcal D}
\newcommand{\cU}{\mathcal U}
\newcommand{\PH}{\mathrm{PH}^{1}_{1}(M)}
\newcommand{\htop}{h_{\mathrm{top}}}
\newcommand{\arr}{\rightsquigarrow}
\newcommand{\arxiv}[1]{\href{https://arxiv.org/abs/#1}{arXiv:#1}}
\newcommand{\drafts}{\href{https://fanyang-math.github.io/research-and-publications.html\#manuscripts-for-comment}{Manuscripts for comment}}
\newcommand{\draft}[2]{\href{https://fanyang-math.github.io/#1.pdf}{\emph{#2}}}
\title[Aperiodic Classes, Newhouse Phenomenon and the Strong Palis Conjecture]
  {Aperiodic Classes, Newhouse Phenomenon\\
   and the Strong Palis Conjecture\\[3pt]
   \normalfont\small A research announcement}
\author[F. Yang]{Fan Yang}
\address{Department of Mathematics, Wake Forest University, Winston-Salem, NC, USA}
\email{yangf@wfu.edu}
\author[J. Yang]{Jiagang Yang}
\address{Departamento de Geometria, Instituto de Matem\'atica e Estat\'istica,
Universidade Federal Fluminense, Niter\'oi, Brazil}
\email{jiagangyang@id.uff.br, yangjg@impa.br}
\date{December 16, 2026}

\begin{document}

\begin{abstract}
Under the guidance of the named authors, ChatGPT 6.3 Astra proposes a proof of the strong $C^1$ Palis
conjecture in any dimension by combining the generic absence of aperiodic classes away from
homoclinic tangencies with generic hyperbolicity of homoclinic classes
away from both tangencies and heterodimensional cycles. To illustrate the main idea, we give a
separate argument in dimension three. We also propose proofs of Pujals'
conjecture on the Newhouse phenomenon in arbitrary dimension and of
generic finiteness of chain recurrence classes for partially hyperbolic
diffeomorphisms of three-manifolds with one-dimensional center.
\end{abstract}

\maketitle

\noindent\textbf{Status of the proofs.}
ChatGPT 6.3 Astra produced all four proofs under our guidance.
\emph{Neither of us has checked the proofs fully.}
We will check, reinterpret and rewrite all the proofs in the near future.
All four drafts are available under \emph{\drafts} on the first author's
research page. We welcome comments.

\section{Main results}

Let $M$ be a closed smooth manifold of dimension $d\geq 2$.
We use $C^1$ genericity throughout. Write $\HT$ for the locus of
homoclinic tangencies and $\Cyc$ for that of heterodimensional cycles,
in both cases for hyperbolic periodic orbits. Set
\[
  \cD=\Diff^1(M)\setminus\overline{\HT},\qquad
  \cU=\Diff^1(M)\setminus\overline{\HT\cup\Cyc}.
\]
We write $x\arr y$ if for every $\varepsilon>0$ there is an
$\varepsilon$-pseudo-orbit of positive length from $x$ to $y$. Mutual
attainability partitions the chain recurrent set into \emph{chain recurrence
classes}. We use $\arr$ also for the induced order on classes.
A class is \emph{aperiodic} if it contains no periodic point.

\begin{main}[Aperiodic classes {\cite[Theorem~1.1]{A}}]\label{thm:A}
For generic $f\in\cD$, every chain recurrence class of $f$ contains a
periodic orbit and hence is a homoclinic class.
\end{main}

\begin{main}[Newhouse phenomenon {\cite[Theorem~A]{B}}]\label{thm:B}
On an open dense subset of $\cD$ the numbers of sinks and sources
are finite and locally constant. For each $f$ in this set, all sinks and
sources of every sufficiently close diffeomorphism are continuations of
those of $f$.
\end{main}

\begin{main}[Strong Palis conjecture {\cite{Pa}, \cite[Theorems~A and~C]{C}}]\label{thm:C}
Every $f\in\Diff^1(M)$ can be $C^1$-approximated by a diffeomorphism
satisfying Axiom~A and the no-cycle condition, or exhibiting a homoclinic
tangency or a heterodimensional cycle.
\end{main}

Write $\PH$ for the open set of $f$ with a dominated splitting
$TM=E^s\oplus E^c\oplus E^u$ into nonzero bundles, where $\dim E^c=1$,
$E^s$ is uniformly contracted and $E^u$ uniformly expanded.

\begin{main}[Finiteness in dimension three {\cite[Theorem~1.1]{D}}]\label{thm:D}
If $d=3$, the number of chain recurrence classes is finite and locally
constant on an open dense subset of $\PH$. Locally, the continuations
of finitely many hyperbolic periodic orbits represent the classes
bijectively and the chain order among them is constant.
\end{main}

\newpage
\section{Aperiodic classes away from homoclinic tangencies}

Theorem~\ref{thm:A} addresses a question of Crovisier, Sambarino and
D.~Yang \cite[after Remark~1.4]{CSY}. Suppose a generic $f\in\cD$ has
an aperiodic class $C$. By the work of the second author \cite{YA}
and \cite[Theorem~1.1]{CSY}, $C$ admits a partially hyperbolic splitting
with nontrivial strong bundles,
\[
 T_CM=E^s\oplus E^c\oplus E^u,\qquad
 \dim E^c=1,\qquad
 \int\log\|Df|_{E^c}\|\,d\mu=0
\]
for every invariant probability $\mu$ on $C$. By Bonatti, Gan and
Wen \cite{BGW}, $C$ is accumulated by nontrivial homoclinic classes.
The difficulty is to put a periodic orbit \emph{in $C$ itself}.

\subsection*{Expansivity on a minimal set}
Fix a minimal set $K\subset C$. If $C$ contained a nondegenerate
Lipschitz arc of small slope over $E^c$, the strong unstable disk of a
periodic orbit approximating $C$ in the Hausdorff topology \cite{Cr}
would meet the strong stable saturation of the arc, and vice versa.
Both chain relations would follow. For $C^1$ arcs this argument goes
back to \cite{BGW} (see also \cite[Proposition~3.7]{CrW}).

Failure of expansivity on $K$ gives distinct pairs whose full orbits
stay arbitrarily close. If the distance has lower limit zero in both
time directions, the central arc joining the two points lies in $C$.
Otherwise one takes limits along a tail on which the pair stays apart.
Using a minimal component of the orientation cover of $E^c$, one
concatenates arbitrarily short secants in a common direction across a
fixed interval, again obtaining a forbidden arc in the limit.
Thus $f|_K$ is expansive \cite[Lemma~3.2]{A}. By Ma\~n\'e's theorem
\cite{M}, $K$ is zero-dimensional, so $f|_K$ is conjugate to a subshift.

\subsection*{Circle maps and the lower bound}
Over a finite type approximation of this subshift we construct a
family of curves. In the resulting model the map on each curve may
depend on the whole itinerary. We seek to realize a perturbation of
a finite family of circle maps over the edge shift of a directed graph,
\[
 (\omega,t)\longmapsto (\sigma\omega,F_{\omega_0}(t)),\qquad
 t\in\mathbb R/\mathbb Z .
\]
The maps may reverse orientation. By \cite[Theorem~4.1]{A}, one can
perturb the family to obtain finitely many robustly isolated classes.
Each is uniformly hyperbolic in the fiber or contains periodic orbits
with fiber exponents of both signs. The existence of a hyperbolic
periodic orbit in each class persists under controlled dependence on
the full itinerary.

In dimension three the perturbation can be realized directly
\cite[\S\S11--12]{A}. In arbitrary dimension, small entropy bounds
the number of overlapping domains in each connected component and
hence its diameter. A simultaneous correction separates the pieces,
allowing independent perturbations. Inside a filtrating neighborhood
the periodic orbits and chains project to the manifold. Baire category
then puts a periodic orbit in $C$. Thus an aperiodic class would satisfy
$\htop(f|_K)\geq\eta(C)>0$ for every minimal $K\subset C$
\cite[Theorem~13.4]{A}.

\subsection*{Why the entropy must vanish}
Positive entropy supplies exponentially many distinguishable orbit segments.
Choose the time direction in which the center multiplier along a long
return is at least one. On each successive segment, a sparse oscillating
perturbation both moves a strong disk near the prescribed endpoint
and increases the center multiplier relative to that segment. Fixing finitely many tests before the random choices
at each scale allows the invariant measure to be chosen afterwards.

Starting on a strong unstable disk of the class and repeating the
circuit gives an orbit with hyperbolic $\omega$-limit set. An unstable
disk of controlled radius meets a strong stable disk of the class,
giving the reverse chain relation. Hyperbolic closing now produces a
periodic orbit in the class. Thus $\htop(f|_K)=0$
\cite[Theorem~14.1]{A}. The perturbations for the two bounds may differ.
Their generic conclusions apply to the same $f$ and $K$, a contradiction.

\newpage
\section{Sinks, sources and expansion of an extremal line}

By Theorem~\ref{thm:B}, if infinitely many sinks or sources occur
generically in an open set $V$, then $V\subset\overline{\HT}$, as
conjectured by Pujals. In $\cD$ the second author \cite{YN} reduced
the problem to accumulation on the homoclinic class of a codimension-one
saddle. Crovisier's ICM survey \cite[Theorems~4.1 and~4.4]{ICM} announces
finiteness and a related extremal-bundle result of Crovisier, Pujals
and Sambarino. The proposed proof in \cite{B} uses neither announcement.

\subsection*{Expansion on a saddle class}
Let $f\in\Diff^\infty(M)$ have only hyperbolic periodic orbits.
If a class $C$ contains a saddle and $T_CM=E\oplus F$ is dominated,
with $E\prec F$ and $\dim F=1$, then $F$ is uniformly expanded
\cite[Theorem~B]{B}. This assertion allows tangencies.

If expansion fails, choose a compact invariant $K\subset C$ minimal
for this property. It supports an ergodic measure $\mu$ with
$\operatorname{supp}\mu=K$ and $\chi_F(\mu)=0$. The normal stable
manifold theorem of Crovisier and D.~Yang \cite{CY} applied to the
suspension of $f^{-1}$ gives arcs tangent to $F$ at their base points.
Their backward iterates shrink uniformly, with no a priori rate.

First return estimates exclude periodic orbits of stable index $d-1$
in $K$. If all invariant measures on $K$ have zero $F$-exponent, one
applies Ma\~n\'e's interval theorem \cite{dMvS} to a one-dimensional
quotient. Otherwise some $y_0\in K$ has exponential backward contraction
along $F$ and is accumulated from both sides by points of its arc outside $K$.

\subsection*{Distortion and overlapping returns}
For an arc $I_y$ of radius $r$ centered at $y\in K$ near $y_0$,
let $h_y(z)$ be the distance to its nearer endpoint and
$d_n^y(z)=|(f^{-n}|_{I_y})'(z)|$ in arc length. For centers admissible
through time $t$ the estimate is \cite[(7.9)]{B}
\[
 h_y(z)^2\sum_{n=R}^t d_n^y(z)^2\leq\eta r^2
 \qquad (z\in I_y,\ t\geq R).
\]
By the Schwarzian chain rule the sum of squares through time $t-1$
controls distortion through time $t$. At selected times one attaches
transverse disks to backward images of a subarc. The volume of disjoint
tubes bounds the sum of the lengths of their core arcs.

Group intersecting tubes at times $i<j$ by $\Delta=j-i$.
For fixed $\Delta$ put $y'=f^{-\Delta}y$ and $z'=f^{-\Delta}z$. Then
$d_j^y(z)=d_\Delta^y(z)d_i^{y'}(z')$. The overlap with largest earlier
index $i_*$ makes $y'$ admissible through $i_*$. A single application
of induction at $y'$ therefore bounds the whole group
\cite[(7.18)--(7.19)]{B}. This avoids any bound on the multiplicity of
overlaps.

Bounded distortion turns shrinkage into uniform decay of
$\|Df^{-n}|_F\|$ on a relative neighborhood of $y_0$ in $K$.
Visits there have positive frequency for $\mu$-typical points,
contradicting $\chi_F(\mu)=0$.

\subsection*{Passage to the \texorpdfstring{$C^1$}{C1} topology}
Smooth approximation and upper semicontinuity of the class of a
continued saddle give the extremal line assertion for generic maps
in $\Diff^1(M)$ \cite[Proposition~8.1]{B}. Now take generic $f\in\cD$.
By \cite{CSY}, a nontrivial homoclinic class with trivial strong unstable
bundle has a dominating center line, now uniformly expanded. A
hypothetical aperiodic class already has a nontrivial uniformly
expanded bundle.

A Hausdorff limit of sinks for maps converging to $f$ lies in one class.
Unless this class is a sink, an expanding cone field nearby precludes
these sinks. If it is a sink, a trapping neighborhood forces the nearby
sinks to be its continuations. Time reversal treats sources.

\subsection*{What follows from Theorems~\ref{thm:A} and~\ref{thm:B}}
The proof of Theorem~\ref{thm:B} is independent of Theorem~\ref{thm:A}.
Both allow heterodimensional cycles. Together they imply that for
generic $f\in\cD$ all but finitely many classes are homoclinic classes
of saddles. Infinitely many such classes could still accumulate on
another saddle class.

\newpage
\section{Homoclinic classes and the strong Palis conjecture}

The weak Palis conjecture in the $C^1$ topology asserts that every
diffeomorphism can be approximated by one which is Morse--Smale or has
a transverse homoclinic intersection. Bonatti, Gan and Wen \cite{BGW} proved it in dimension
three and Crovisier \cite{CrW} in arbitrary dimension. The strong
conjecture implies the weak one \cite{CrW}. Pujals and Sambarino
\cite{PS} proved the strong conjecture on surfaces. Crovisier and
Pujals \cite{CPu} proved density of essentially hyperbolic
diffeomorphisms in $\cU$ in any dimension.

\subsection*{Reduction in arbitrary dimension}
Theorem~\ref{thm:C} is equivalent to the conjunction of the following
two assertions for generic $f\in\cU$.
\begin{itemize}
\item[(i)] Every chain recurrence class contains a periodic orbit.
\item[(ii)] Every homoclinic class is hyperbolic.
\end{itemize}
Indeed, density of Axiom~A diffeomorphisms without cycles in $\cU$
gives (i) and (ii) by openness and spectral decomposition. Conversely,
by (i) and Bonatti--Crovisier \cite{BC} every class is homoclinic,
hence hyperbolic by (ii). A Hausdorff limit of distinct classes would
lie in a single hyperbolic class. Local product structure would give
both chain relations with that class, a contradiction. Finiteness gives
isolation, shadowing gives Axiom~A, and a cycle would identify the
classes involved \cite[Lemma~1.1]{C}. Outside $\cU$ the approximation
follows by definition.

Assertion (i) is hypothesis (AP) of \cite[Theorem~C]{C}. It follows
by restricting Theorem~\ref{thm:A} to $\cU\subset\cD$.
The proof of (ii) in \cite[Theorem~B]{C} is independent of (i).
Neither step uses the Newhouse result.

\subsection*{Excluding strong stable pairs}
For a nonhyperbolic homoclinic class $H$, Crovisier and Pujals
\cite{CPu} give, up to time reversal, a dominated splitting
\[
 T_HM=E^{cs}\oplus E^{cu}=(E^{ss}\oplus E)\oplus(F\oplus E^{uu}).
\]
The line $E$ fails to contract uniformly. The bundle $F$ is trivial
or a line failing to expand uniformly. The two halves are thin trapped
for $f$ and $f^{-1}$, respectively. If $W^{ss}(x)\cap H=\{x\}$ for
all $x\in H$, then $H$ lies in a locally invariant submanifold tangent
to $E\oplus E^{cu}$ \cite{BCm}. Applied to $f^{-1}$,
\cite[Theorem~6]{CPu} then gives hyperbolicity or arbitrarily close
heterodimensional cycles.

The unstable disks of a dense family of saddles cut a periodic stable
disk in points ordered modulo the strong stable plaques. If two such
transverse intersections on disjoint orbits lay on one strong leaf,
a perturbation would create a heterodimensional cycle.
Thus their order persists. A shear on a returning disk rules out a
strong stable pair in the stable manifold of a periodic point. Wen's connecting
lemma and an analysis of boundary points reduce the remaining case
to a pair approached from a common side \cite[\S\S15--18]{C}.

Two center-stable and two center-unstable plaques give four intersections.
Domination makes the transverse separation grow relative to the distance
along the strong stable leaf. A Schauder fixed point argument selects a
perturbation at up to two nearby times. With two weak lines the limiting
center-stable plaque may be nonunique. Varying it in a connected family
at the fixed parameter restores comparable distances. After rescaling,
the displacement along $E$ contradicts the order \cite[\S\S19--20]{C}.

\subsection*{A direct proof in dimension three}
In \cite[Theorem~A]{C} one treats a whole nonhyperbolic saddle class
or a minimal subset of an aperiodic class. One first realizes an open
ball of families of circle maps. A cycle in the filtrating region would
project to a heterodimensional cycle, excluded throughout the ball.
Only then does \cite[Theorem~2.1]{C} give a parameter with uniform fiber
hyperbolicity on each class meeting the region. Baire category gives
hyperbolicity of each compact chain-transitive set in a fixed neighborhood.
For the minimal set this contradicts neutrality of the center.
This argument needs no hypothesis (AP).

\newpage
\section{Finiteness in dimension three}

In dimension three domination at both indices gives $\PH\subset\cD$.
Theorem~\ref{thm:D} addresses Bonatti's finiteness conjecture on this
open set. Crovisier, Potrie and Sambarino \cite{CPS} obtained finiteness
of quasi-attractors and, by inversion, quasi-repellers on an open dense
set. It remains to control classes of neither type.

An intermediate bound on the number of classes with entropy at least
$a$, for every $a>0$, would still allow infinitely many classes with
entropies tending to zero. The proof in \cite{D} works without a
lower entropy bound and uses none of Theorems~\ref{thm:A}--\ref{thm:C}.

\subsection*{Limits of distinct classes}
Suppose that pairwise distinct classes $C_i$ of a generic $f\in\PH$
converge to $K$ in the Hausdorff topology. Then $K$ lies in one class
$H$. Up to a subsequence and time reversal, $C_i\not\arr H$. Thus
\[
              W^{uu}(z)\cap W^{ss}(y)=\varnothing
              \qquad (z\in C_i,\ y\in H).
\]
If $K$ is not zero-dimensional, a first exit argument for small
continua produces a strong stable or strong unstable interval in $K$.
The missing chain relation distinguishes the two cases.

An unstable interval gives a compact invariant $W^{uu}$-saturated set
$\Lambda\subset K$ and hence an ergodic measure $\mu$ of positive
entropy on $\Lambda$. If $\chi^c(\mu)<0$, dominated Pesin theory
\cite{BBG} gives a periodic orbit in $\Lambda$ whose stable disk
forces $C_i\arr H$. Otherwise the entropy formula of Gan, Tong and
the second author \cite{GTY} gives
\[
                 h_\mu(f^{-1},W^{ss})=h_\mu(f)>0 .
\]
Some strong stable plaque contains three distinct points
of $\Lambda$, since at most two points per plaque would give zero
leafwise entropy. Project their unstable plaques along strong stable
leaves. The missing intersections force two of the three projected
plaques to have the same germ, contrary to the generic separation
property of Crovisier, Potrie and Sambarino \cite{CPS}.

For a stable interval put $g=f^{-1}$. The missing relation is now
$H\not\arr_g C_i$. The preceding exclusion
of unstable intervals gives totally disconnected local transversals to
a minimal unstable lamination $\Lambda$ for $g$ in $K$. The missing
relation rules out a hyperbolic subset of $K$ with expanding $g$-center.
One then excludes the quasi-attractor case for $\Lambda$ and hence any
negative-center periodic orbit in $\Lambda$. A section with variable
return time, inspired by \cite{CPo}, gives a compact invariant set in
$\Lambda$ meeting each strong unstable leaf of $g$ at most once. It
lies in a locally invariant surface by \cite{BCm}. The surface criterion
in \cite{CPu} yields precisely the forbidden hyperbolic set.
This proves that $K$ is zero-dimensional \cite[Proposition~2.6]{D}.

\subsection*{Relative finiteness}
A finite clopen partition of $K$ provides symbols for nearby orbits.
A full itinerary determines a curve, and the dynamics on these curves
induces a family of circle maps. The difficulty is that two invariant
sets near $K$ may belong to the same class by chains that leave the
neighborhood.

Accordingly, \cite[Theorem~3.1]{D} uses nested interval domains
$D_0\Subset D_{\rm out}$ in the vertex circles. After a small
perturbation, compact invariant internally chain-transitive sets over
$D_0$ occupy only finitely many classes for chains over $D_{\rm out}$.
The bound persists under controlled dependence on the full itinerary.
The chains may be taken in the maximal invariant set over $D_{\rm out}$
and hence project to the manifold.

The resulting local bound counts ambient classes carrying an entire
internally chain-transitive set near $K$ \cite[Proposition~4.1]{D}.
Baire category transfers this bound to $f$, contradicting $C_i\to K$
since each $C_i$ is itself internally chain transitive. The closing
lemma, continuation and closedness of the chain relation give local
constancy of the number and order of the classes. No continuity of
the classes in the Hausdorff topology is asserted.

\newpage
\section*{Realizing the circle maps in dimension three}
In \cite[\S11]{A}, \cite[\S12]{C} and \cite[\S\S5--6]{D}, both strong
bundles are lines. Stop the future and past words separately when the
logarithms of unstable and inverse stable expansion reach a prescribed
size. In \cite{D}, the width at fixed height is at most $w_n=e^{-(1-\beta)n}$,
while the cutoff radius is $b_n=e^{-(1+\beta)n}$. Choosing a height coordinate whose differential is
$O(w_n^\alpha)$ on the strong plane reduces the displacement to $O(w_n^{1+\alpha})$. For
$0<\beta<\alpha/(2+\alpha)$ the $C^1$ cost is
$O(w_n^\alpha+w_n^{1+\alpha}/b_n)=o(1)$, independently of the number
of disjoint supports.

\end{document}